\documentclass[11pt,a4paper,reqno]{amsart}
\usepackage[T1]{fontenc}
\usepackage[utf8]{inputenc}
\usepackage{lmodern}
\usepackage[width=14.6cm,height=22.7cm,centering]{geometry}
\usepackage{amssymb,microtype,needspace}
\usepackage[hidelinks]{hyperref}
\hypersetup{
  pdftitle={Nowhere Winding Symbols and Complex Symmetry of Toeplitz Operators},
  pdfauthor={Marcos S. Ferreira},
  pdfkeywords={Toeplitz operator, complex symmetry, nowhere winding curve, self-commutator, irreducibility}}
\newcommand{\DOI}[1]{\href{https://doi.org/#1}{doi:\nolinkurl{#1}}}
\newcommand{\T}{\mathbb T}
\newcommand{\C}{\mathbb C}
\newcommand{\R}{\mathbb R}
\newcommand{\Z}{\mathbb Z}
\newcommand{\ii}{\mathrm i}
\newcommand{\vp}{\varphi}
\newcommand{\M}{\mathcal M}
\DeclareMathOperator{\Ind}{Ind}
\DeclareMathOperator{\tr}{tr}
\DeclareMathOperator{\ran}{ran}
\DeclareMathOperator{\spn}{span}
\DeclareMathOperator{\impart}{Im}
\newtheorem{theorem}{Theorem}[section]
\newtheorem{lemma}[theorem]{Lemma}
\newtheorem{proposition}[theorem]{Proposition}
\newtheorem{corollary}[theorem]{Corollary}
\theoremstyle{definition}
\newtheorem{example}[theorem]{Example}
\numberwithin{equation}{section}
\title[Nowhere winding symbols and complex symmetry]{Nowhere winding symbols and complex symmetry\\ of Toeplitz operators}
\author{Marcos S. Ferreira}
\address{Departamento de Ciências Exatas, Universidade Estadual de Santa Cruz, Ilh\'eus, Bahia, Brazil}
\email{msferreira@uesc.br}
\date{}

\begin{document}
\begin{abstract}
A nowhere winding trigonometric polynomial of degree four can induce
an irreducible Toeplitz operator that fails to be unitarily equivalent
to its transpose. We give an explicit example and characterize complex
symmetry for symbols $\rho+\ii\rho^2$ when the real trigonometric
polynomial $\rho$ has exactly two positive frequencies, $1$ and $d$.
For $d=2$, complex symmetry is equivalent to the vanishing of the cubic
trace of the self-commutator. For $d\geq3$, all odd traces vanish.
For each compact interval $[m,M]$ with $m<M$, we construct two such
operators with common spectrum and essential spectrum
$\{x+\ii x^2:m\leq x\leq M\}$. Exactly one is complex symmetric.
\end{abstract}
\maketitle

\section{Introduction}

Let $\T$ be the unit circle with normalized arc length measure $dm$.
We identify the Hardy space $H^2$ with the closed span of the monomials
$e_n(z)=z^n$, $n\geq0$, in $L^2(\T)$. Let $P$ be the orthogonal
projection onto $H^2$. For $\vp\in C(\T)$ the Toeplitz operator with
symbol $\vp$ is given by $T_\vp f=P(\vp f)$.

A bounded operator $T$ is \emph{complex symmetric} if $CTC=T^*$ for
some conjugation $C$, that is, a conjugate-linear isometric involution.
For a continuous symbol, complex symmetry imposes a geometric restriction.
Noor \cite[Theorem~5]{Noor} proved that if $T_\vp$ is complex symmetric,
then $\vp$ is \emph{nowhere winding}, meaning that its winding number
satisfies
\[
   \Ind_\vp(\lambda)=0
   \qquad\text{for all }\lambda\in\C\setminus\vp(\T).
\]
At the end of \cite[\S 3]{Noor} he asked whether this condition is
sufficient. The following example gives a negative answer.

\begin{theorem}\label{thm:main}
Let
\begin{equation}\label{eq:example}
  \rho(z)=z+z^{-1}+\ii z^2-\ii z^{-2},
  \qquad \vp=\rho+\ii\rho^2 .
\end{equation}
Then $\vp$ is a nowhere winding trigonometric polynomial of degree four.
The operator $T_\vp$ is irreducible and fails to be unitarily equivalent
to its transpose. In particular, it is not complex symmetric. Its
self-commutator $K=T_\vp^*T_\vp-T_\vp T_\vp^*$ has rank four and
\[
   \tr(K^3)=96 .
\]
\end{theorem}

Chen, Lee and Zhao \cite[Proposition~3.2]{CLZ} proved that the
nowhere winding condition is necessary even for unitary equivalence to
the transpose. They asked whether the converse holds and gave a positive answer
for a special class of symbols in \cite[Proposition~3.3]{CLZ}.
Theorem~\ref{thm:main} shows that the converse fails in general.

\Needspace{10\baselineskip}
The example comes from varying the parametrization of a parabolic arc.
In \cite[\S 4]{Noor}, a path traversed once and retraced with the same
parametrization in reverse gives a symbol satisfying $\vp(z)=\vp(\bar z)$.
Its Toeplitz matrix is symmetric. We consider the family
\begin{equation}\label{eq:family}
  \rho(z)=c+az+\bar a z^{-1}+bz^d+\bar b z^{-d},
  \qquad \vp=p\circ\rho,\qquad p(x)=x+\ii x^2,
\end{equation}
where $c\in\R$, $a,b\in\C\setminus\{0\}$ and $d\geq2$ is an integer.
As the phase of $b$ varies, the range of $\vp$ remains a parabolic arc.
Whether $T_\vp$ is complex symmetric depends on the relative phases of
the two Fourier coefficients.

The criterion is $\impart(b\bar a^{\,d})=0$. For $d=2$ the cubic trace
detects this condition. For $d\geq3$ the self-commutator is always
unitarily equivalent to its negative. We exploit this distinction in
Theorem~\ref{thm:arc} to compare operators with the same spectrum.

\section{Two positive frequencies}\label{sec:symmetry}

The winding condition follows from the real parametrization alone.

\begin{lemma}\label{lem:winding}
If $\rho\in C(\T,\R)$ and $h\colon\rho(\T)\to\C$ is continuous, then
$h\circ\rho$ is nowhere winding.
\end{lemma}

\begin{proof}
The set $\rho(\T)$ is a compact interval $I$. Fix $u\in I$. The homotopy
\[
  (s,z)\longmapsto h\big((1-s)\rho(z)+su\big),\qquad 0\leq s\leq1,
\]
contracts $h\circ\rho$ to the constant $h(u)$ inside $h(I)$.
For every $\lambda\notin h(I)$ this is a homotopy in
$\C\setminus\{\lambda\}$, so the winding number about $\lambda$ is zero.
\end{proof}

Let $J$ denote coefficientwise conjugation in the monomial basis.
The transpose of $T$ in this basis is $T^{\mathrm t}=JT^*J$.
An antiunitary is a surjective conjugate-linear isometry.
We will use the equivalence
\begin{equation}\label{eq:anti}
  T\text{ is unitarily equivalent to }T^{\mathrm t}
  \quad\Longleftrightarrow\quad
  QTQ^{-1}=T^*\text{ for some antiunitary }Q .
\end{equation}
Indeed, $UTU^*=JT^*J$ for a unitary $U$ precisely when $Q=JU$
satisfies the equation on the right. In particular, complex symmetry
implies unitary equivalence to the transpose.

\begin{theorem}\label{thm:criterion}
For every generator in \eqref{eq:family}, the symbol $\vp$ is nowhere
winding and $T_\vp$ is irreducible. The following conditions are equivalent.
\begin{enumerate}
\item[\textup{(i)}] $T_\vp$ is complex symmetric.
\item[\textup{(ii)}] $T_\vp$ is unitarily equivalent to its transpose.
\item[\textup{(iii)}] $\impart(b\bar a^{\,d})=0$.
\end{enumerate}
\end{theorem}

Ko and Lee \cite{KL} studied the conjugations
$C_\eta f(z)=\overline{f(\eta\bar z)}$, $\eta\in\T$.
Theorem~\ref{thm:criterion} allows an arbitrary conjugation. The proof
shows that whenever one works, some $C_\eta$ also works.

We use a finite-rank operator that records the difference
between squaring the symbol and squaring its Toeplitz operator. Put
\[
   A=T_\rho,\qquad D=T_{\rho^2}-A^2,\qquad
   H_\rho f=(I-P)(\rho f)\quad(f\in H^2).
\]
Since multiplication by $\rho$ is self-adjoint on $L^2(\T)$, inserting
$P+(I-P)$ between the two factors of multiplication by $\rho$ gives
\begin{equation}\label{eq:defect}
   D=H_\rho^*H_\rho,\qquad T_\vp=A+\ii(A^2+D).
\end{equation}
\Needspace{14\baselineskip}
For $j\geq0$ write $\M_j=\spn\{e_{jd},\ldots,e_{jd+d-1}\}$ and identify
each block with $\C^d$ in this order. Let $u_0,\ldots,u_{d-1}$ be the
standard basis of $\C^d$, let $E_{jk}=u_j u_k^*$ and put
$S=\sum_{j=0}^{d-2}E_{j+1,j}$.

\begin{lemma}\label{lem:blocks}
With respect to $H^2=\bigoplus_{j\geq0}\M_j$, one has
\begin{equation}\label{eq:blocks}
 A=\begin{pmatrix}
 A_0&R^*&0&\cdots\\
 R&A_0&R^*&\ddots\\
 0&R&A_0&\ddots\\
 \vdots&\ddots&\ddots&\ddots
 \end{pmatrix},\qquad
 D=D_0\oplus0\oplus0\oplus\cdots,
\end{equation}
where
\[
 A_0=cI_d+aS+\bar a S^*,\qquad R=bI_d+aE_{0,d-1},\qquad D_0=RR^*.
\]
Moreover, $\ran D=\M_0$ and for every $n\geq0$,
\begin{equation}\label{eq:cyclic}
   \M_0+A\M_0+\cdots+A^n\M_0
   =\M_0\oplus\M_1\oplus\cdots\oplus\M_n .
\end{equation}
\end{lemma}

\begin{proof}
The matrix of $A$ follows by grouping consecutive monomials in blocks
of size $d$. Multiplication by $bz^d$ moves each block into the next,
whereas $az$ sends only the last monomial of a block across its
boundary. The negative frequencies give the adjoint entries.

The operator $H_\rho$ vanishes on $\M_j$ for $j\geq1$. Its restriction
to $\M_0$ has matrix $R^*$ in the range basis
$(z^{-d},z^{-d+1},\ldots,z^{-1})$. Equation~\eqref{eq:defect} gives
$D_0=RR^*$. Since $R$ is triangular with diagonal $b\ne0$, it is
invertible, which proves the range assertion. Finally, $A\M_j$ has no
component beyond $\M_{j+1}$ and its projection onto $\M_{j+1}$ is
surjective. This proves \eqref{eq:cyclic} by induction.
\end{proof}

\begin{proof}[Proof of Theorem~\ref{thm:criterion}]
The winding assertion follows from Lemma~\ref{lem:winding}.
For $\omega\in\T$, the unitary $U_\omega f(z)=f(\omega z)$ conjugates
$T_\vp$ to $T_{\vp(\omega\,\cdot)}$. Taking $\omega=\bar a/|a|$
replaces $a,b$ by
\[
     r=|a|>0,\qquad \beta=b\,\bar a^{\,d}/|a|^d .
\]
We retain the same notation for the rotated operators and blocks.

Suppose first that $Q$ is an antiunitary satisfying $QT_\vp Q^{-1}=T_\vp^*$. By conjugate linearity and \eqref{eq:defect},
\[
   QAQ^{-1}-\ii Q(A^2+D)Q^{-1}=A-\ii(A^2+D).
\]
Both conjugated operators on the left are self-adjoint. Comparing real
and imaginary parts shows that $Q$ commutes with $A$ and $D$.
The same commutation relations hold if $Q$ is the orthogonal projection
onto a reducing subspace for $T_\vp$, since it then commutes with
$T_\vp$ and $T_\vp^*$.

In either case $Q$ preserves $\M_0=\ran D$ and $\M_0^\perp=\ker D$,
so it commutes with the projection $P_0$ onto $\M_0$.
Consequently $Q_0=Q|_{\M_0}$ commutes with $A_0$, $D_0$ and
\[
    L=P_0A(I-P_0)A|_{\M_0}=R^*R .
\]
The key identity is
\begin{equation}\label{eq:ends}
 D_0-L=RR^*-R^*R=r^2(E_{00}-E_{d-1,d-1}).
\end{equation}
The eigenspace for the real eigenvalue $r^2$ is $\C u_0$. Thus
$Q_0u_0=\lambda u_0$ for some scalar $\lambda$. With $u_{-1}=0$,
the recurrence
\[
  r u_{j+1}=(A_0-cI_d)u_j-r u_{j-1},\qquad 0\leq j\leq d-2,
\]
has real coefficients, so $Q_0u_j=\lambda u_j$ for all $j$,
including when $Q_0$ is conjugate-linear.

\Needspace{7\baselineskip}
If $Q$ is antiunitary, $|\lambda|=1$. Commuting $Q_0$ past $D_0$
in the identity
\[
 D_0u_0=(|\beta|^2+r^2)u_0+r\beta u_{d-1}
\]
gives $\bar\beta=\beta$. Thus \textup{(ii)} implies \textup{(iii)}.
Conversely, if $\beta$ is real, the rotated generator, and hence its
parabolic symbol, is invariant under $z\mapsto\bar z$. The Fourier
coefficients at $n$ and $-n$ coincide. The Toeplitz matrix is symmetric,
so $J$ implements complex symmetry in these coordinates. In the original coordinates the conjugation is
$U_\omega^*JU_\omega=C_{\omega^2}$. This proves that \textup{(iii)}
implies \textup{(i)}, and \eqref{eq:anti} gives the remaining implication.

If $Q$ is a reducing projection, then $Q_0=\lambda I_d$ with
$\lambda\in\{0,1\}$. Commutation with $A$ and \eqref{eq:cyclic}
give $Q=\lambda I$ on a dense subspace and hence on $H^2$. This proves
irreducibility.
\end{proof}

\begin{corollary}\label{cor:generic}
For fixed $d\geq2$, the parameters in \eqref{eq:family} for which
$T_\vp$ fails to be unitarily equivalent to its transpose form an
open dense subset of $\R\times(\C\setminus\{0\})^2$.
\end{corollary}

\begin{proof}
By Theorem~\ref{thm:criterion} the complement is the zero set of
the continuous function $(c,a,b)\mapsto\impart(b\bar a^{\,d})$.
For fixed $c$ and $a$, it restricts $b$ to the real line through
$a^d$ and the origin. An arbitrarily small change of the phase of $b$
moves it off this line.
\end{proof}

\section{The cubic trace and the counterexample}\label{sec:cubic}

We write $[A,B]=AB-BA$. The following trace obstruction comes from
the spectral symmetry of the self-commutator used by Bu, Chen and
Zhu \cite{BCZ}.

\begin{lemma}\label{lem:odd}
If $T$ is unitarily equivalent to its transpose and $K=[T^*,T]$ has
finite rank, the nonzero eigenvalues of $K$ occur in opposite pairs
with equal multiplicities. In particular,
$\tr(K^{2n-1})=0$ for every $n\geq1$.
\end{lemma}

\begin{proof}
Choose an antiunitary $Q$ as in \eqref{eq:anti}. Then $QKQ^{-1}=-K$.
Since $K$ is self-adjoint, its eigenvalues are real, so $Q$ maps the
eigenspace for $\lambda$ bijectively onto that for $-\lambda$. Their
contributions to the trace of every odd power cancel.
\end{proof}

For the rest of the section let $T=T_\vp$ and $K=[T^*,T]$ for
\eqref{eq:family}. We return to the original coefficients $a,b$.
From \eqref{eq:defect} we have
\[
 K=2\ii[A,A^2+D]=2\ii[A,D].
\]
The operator $AD$ vanishes on $\M_0^\perp$ and maps $\M_0$ into
$\M_0\oplus\M_1$. Since $DA=(AD)^*$, Lemma~\ref{lem:blocks} yields
\begin{equation}\label{eq:K}
 K=2(F\oplus0),\qquad
 F=\begin{pmatrix} B&X^*\\X&0\end{pmatrix},
 \quad B=\ii[A_0,D_0],\quad X=\ii RD_0 ,
\end{equation}
where $F$ acts on $\M_0\oplus\M_1$. Since $X$ is invertible,
$F(u,v)=0$ implies first $u=0$ and then $v=0$. Thus
\begin{equation}\label{eq:rank}
          \operatorname{rank} K=2d .
\end{equation}

\begin{proposition}\label{prop:cubic}
For $d=2$ in \eqref{eq:family},
\begin{equation}\label{eq:cubic}
 \tr(K^3)=96|a|^2|b|^4\,\impart(b\bar a^2).
\end{equation}
In particular, $T_\vp$ is complex symmetric if and only if
$\tr(K^3)=0$.
\end{proposition}

\begin{proof}
The two diagonal blocks of $F^3$ in \eqref{eq:K} are
$B^3+BX^*X+X^*XB$ and $XBX^*$. By cyclicity of the trace,
\[
  \tr(K^3)=8\big(\tr(B^3)+3\tr(BX^*X)\big).
\]
The Hermitian matrix $B$ is a traceless $2\times2$ matrix, so
$\tr(B^3)=0$. Writing $L=R^*R$, we have $X^*X=D_0LD_0$.
The Cayley--Hamilton identity for $D_0$ gives
\begin{align*}
 D_0BD_0
 &=\ii(D_0A_0D_0^2-D_0^2A_0D_0)\\
 &=\ii\det(D_0)(A_0D_0-D_0A_0)=|b|^4 B ,
\end{align*}
since $\det D_0=|\det R|^2=|b|^4$. It follows that
\begin{equation}\label{eq:reducedtrace}
 \tr(K^3)=24\tr(D_0BD_0L)=24|b|^4\tr(BL).
\end{equation}

To evaluate this last trace, write $t=\impart(b\bar a^2)$. From
\[
 A_0=\begin{pmatrix}c&\bar a\\a&c\end{pmatrix},
 \qquad
 D_0=\begin{pmatrix}|a|^2+|b|^2&a\bar b\\
                     \bar a b&|b|^2\end{pmatrix}
\]
the diagonal entries of $B=\ii[A_0,D_0]$ are $-2t$ and $2t$.
Also $\tr(BD_0)=0$ by cyclicity. The identity \eqref{eq:ends} in
the original coordinates reads
$D_0-L=|a|^2(E_{00}-E_{11})$. Hence
\[
 \tr(BL)=\tr(BD_0)-|a|^2\tr\big(B(E_{00}-E_{11})\big)
        =4|a|^2t .
\]
Substitution in \eqref{eq:reducedtrace} proves \eqref{eq:cubic}.
The final assertion follows from Theorem~\ref{thm:criterion}, since
$a$ and $b$ are nonzero.
\end{proof}

\begin{proof}[Proof of Theorem~\ref{thm:main}]
In \eqref{eq:family} take $c=0$, $a=1$, $b=\ii$ and $d=2$.
The coefficient of $z^4$ in $\vp$ is $-\ii$, so $\vp$ has degree
four. Lemma~\ref{lem:winding} gives the winding assertion.
Equations~\eqref{eq:rank} and \eqref{eq:cubic} yield
$\operatorname{rank}K=4$ and $\tr(K^3)=96$.
Lemma~\ref{lem:odd} therefore excludes unitary equivalence to the
transpose and hence complex symmetry. Irreducibility follows from
Theorem~\ref{thm:criterion}.
\end{proof}

\begin{corollary}\label{cor:phase}
For $\theta\in\R$ let
\[
 \rho_\theta(z)=z+z^{-1}+e^{\ii\theta}z^2+e^{-\ii\theta}z^{-2},
 \qquad T_\theta=T_{p\circ\rho_\theta}.
\]
Then $\tr([T_\theta^*,T_\theta]^3)=96\sin\theta$, and $T_\theta$ is
complex symmetric precisely when $\theta\in\pi\Z$.
\end{corollary}

\begin{proof}
Apply Proposition~\ref{prop:cubic} with $a=1$ and $b=e^{\ii\theta}$.
\end{proof}

\section{Vanishing of all odd traces}\label{sec:odd}

For $d=2$ the two endpoint coordinates of a block are adjacent.
For $d\geq3$ there is no direct coupling between them in $A_0$.
This permits a change of signs on the two blocks of \eqref{eq:K}
that reverses the self-commutator.

\begin{proposition}\label{prop:odd}
Suppose $d\geq3$ in \eqref{eq:family}. There is a self-adjoint unitary
$U$ on $H^2$ such that
\[
    U[T_\vp^*,T_\vp]U^*=-[T_\vp^*,T_\vp].
\]
In particular, for $K=[T_\vp^*,T_\vp]$ one has
$\tr(K^{2n-1})=0$ for all $n\geq1$, independently of $a$ and $b$.
\end{proposition}

\begin{proof}
In a single copy of $\C^d$, let $E=E_{00}+E_{d-1,d-1}$ be the
projection onto the two endpoint coordinates and put $V=2E-I_d$.
The matrix $R=bI_d+aE_{0,d-1}$ leaves both $\ran E$ and $\ker E$
invariant. Thus $V$ commutes with $R$, $R^*$ and $D_0=RR^*$.
Moreover,
\[
 N:=D_0-|b|^2I_d
 =|a|^2E_{00}+a\bar b E_{0,d-1}+\bar a b E_{d-1,0}=ENE .
\]
The tridiagonal form of $A_0$ gives $EA_0E=cE$ for $d\geq3$.
Consequently,
\[
 [A_0,D_0]=[A_0,N]=(I_d-E)A_0N-NA_0(I_d-E).
\]
This matrix has only off-diagonal blocks relative to
$\ran E\oplus\ker E$. As $V$ acts by opposite signs on the two
summands, the matrices in \eqref{eq:K} satisfy
\[
                VBV=-B,\qquad VXV=X .
\]
It follows that $U=V\oplus(-V)\oplus I$ on
$\M_0\oplus\M_1\oplus(\M_0\oplus\M_1)^\perp$ satisfies $UKU^*=-K$.
Since $K$ has finite rank, unitary invariance of the trace gives
$\tr(K^{2n-1})=-\tr(K^{2n-1})$ for every $n\geq1$.
\end{proof}

\begin{example}\label{ex:invisible}
For $d\geq3$ consider
\[
  \rho_{d,\theta}(z)=z+z^{-1}+e^{\ii\theta}z^d+e^{-\ii\theta}z^{-d}.
\]
By Theorem~\ref{thm:criterion}, the operator $T_{p\circ\rho_{d,\theta}}$
is complex symmetric exactly when $\sin\theta=0$. In particular,
$\theta=0$ gives a complex symmetric operator, whereas $\theta=\pi/2$
gives one that fails to be unitarily equivalent to its transpose.
Both self-commutators have rank $2d$ and all their odd traces vanish.
\end{example}

\section{Different symmetries on the same parabolic arc}\label{sec:spectrum}

The two generators in Example~\ref{ex:invisible} have different ranges.
Indeed, $\rho_{d,0}(1)=4$, whereas
\[
   \rho_{d,\pi/2}(e^{\ii t})=2\cos t-2\sin(dt)<4
\]
for every $t$, since $\cos t=1$ forces $\sin(dt)=0$. To compare the
operators on the same arc we first determine their spectra, then
rescale the generators. We write $\sigma_e$ for the Fredholm essential
spectrum and $\sigma_p$ for the point spectrum.

\begin{proposition}\label{prop:spectrum}
Let $\rho$ be a nonconstant real trigonometric polynomial and let
$\vp=p\circ\rho$. Then
\[
 \sigma(T_\vp)=\sigma_e(T_\vp)=p(\rho(\T)),\qquad
 \sigma_p(T_\vp)=\sigma_p(T_\vp^*)=\varnothing .
\]
Every point of $\sigma(T_\vp)$ belongs to the continuous spectrum.
\end{proposition}

\begin{proof}
By Lemma~\ref{lem:winding}, $\vp$ is nowhere winding. For a continuous
symbol $\psi$, the essential spectrum is $\psi(\T)$ and the nowhere
winding condition is equivalent to $\sigma(T_\psi)=\sigma_e(T_\psi)$
\cite[Proposition~2]{Ferreira}. In fact, outside $\psi(\T)$ the
Toeplitz index theorem gives Fredholm index zero in the nowhere
winding case. Coburn's alternative then makes $T_\psi-\lambda I$
invertible. This proves the spectral equalities for $\vp$.

Suppose $T_\vp f=(x+\ii x^2)f$ with $\|f\|=1$ and $x\in\rho(\T)$.
Taking the inner product with $f$ and separating real and imaginary
parts gives
\[
   \int_\T \rho |f|^2\,dm=x,\qquad
   \int_\T \rho^2 |f|^2\,dm=x^2 .
\]
It follows that
\[
       \int_\T (\rho-x)^2|f|^2\,dm=0.
\]
Since $\rho$ is a nonconstant trigonometric polynomial, its level set
at $x$ is finite. Indeed, multiplying $\rho-x$ by a sufficiently high
power of $z$ gives a nonzero polynomial. Thus $f=0$ almost everywhere,
a contradiction. The same argument with $-\ii$ in place of $\ii$ applies
to the adjoint $T_{\bar\vp}$.

Finally, for $\lambda\in\sigma(T_\vp)$ the operator $T_\vp-\lambda I$
is injective and its range is dense, since
$\ker(T_\vp^*-\bar\lambda I)=\{0\}$. Surjectivity would imply
invertibility by the bounded inverse theorem. This proves the assertion
about the continuous spectrum.
\end{proof}

\Needspace{15\baselineskip}
\begin{theorem}\label{thm:arc}
Fix an integer $d\geq3$ and a nondegenerate compact interval $[m,M]$.
There are two nowhere winding trigonometric symbols $\vp_1,\vp_2$ of
degree $2d$ such that $T_j=T_{\vp_j}$, $j=1,2$, are irreducible and
nonnormal, with
\[
 \vp_j(\T)=\sigma(T_j)=\sigma_e(T_j)=p([m,M]).
\]
Neither $T_j$ nor its adjoint has eigenvalues. Their self-commutators
$K_j=[T_j^*,T_j]$ satisfy
\[
    \operatorname{rank}K_j=2d,\qquad
    \tr(K_j^{2n-1})=0\quad(n\geq1).
\]
Nevertheless, $T_1$ is complex symmetric and $T_2$ is not unitarily
equivalent to its transpose.
\end{theorem}

\begin{proof}
Take $g_1=\rho_{d,0}$ and $g_2=\rho_{d,\pi/2}$ from
Example~\ref{ex:invisible}. Write $g_j(\T)=[m_j,M_j]$ and set
\[
    s_j=\frac{M-m}{M_j-m_j},\qquad
    \rho_j=m+s_j(g_j-m_j),\qquad \vp_j=p\circ\rho_j .
\]
Both $s_j$ are positive, so $\rho_j(\T)=[m,M]$. Write $a_j,b_j$ for the Fourier
coefficients of $\rho_j$ at $1,d$, respectively. Then
$(a_1,b_1)=(s_1,s_1)$ and $(a_2,b_2)=(s_2,\ii s_2)$. In particular,
\[
   \impart(b_1\bar a_1^{\,d})=0,\qquad
   \impart(b_2\bar a_2^{\,d})=s_2^{d+1}>0 .
\]
The coefficient of $z^{2d}$ in $\vp_j$ is $\ii b_j^2\ne0$.

Theorem~\ref{thm:criterion} gives the winding, irreducibility and
symmetry assertions. Equation~\eqref{eq:rank} implies nonnormality,
and Proposition~\ref{prop:odd} gives the trace identities.
Proposition~\ref{prop:spectrum} gives the remaining spectral assertions.
\end{proof}

Thus the relative phase in \eqref{eq:family} can distinguish complex
symmetry even when the symbol range, spectrum, essential spectrum and
every odd trace of the self-commutator agree.

\subsection*{Declaration of AI assistance}
The author used ChatGPT 6.3 Astra (OpenAI) to assist in revising the manuscript’s text and to suggest refinements to the mathematical arguments—specifically, to verify the calculations of the matrix trace in Proposition 3.2. The author assumes full responsibility for the mathematical arguments.

\end{document}